\documentclass[jmp,amsmath,amssymb,reprint,leqno]{revtex4-1}

\def\al{\alpha}
\def\At{{\widetilde{A}}}

\def\be{\beta}
\def\bh{{\bar h\,}}
\def\bi{{\bar\imath\,}}
\def\bj{{\bar\jmath\,}}
\def\bk{{\bar k\,}}
\def\bl{{\bar l\,}}
\def\Bt{{\widetilde{B}}}

\def\C{\CC^{\ts1|1}}
\def\CC{{\mathbb{C}}}
\def\CN{\CC^{\ts N|N}}

\def\de{\delta}
\def\De{\Delta}

\def\End{\operatorname{End}\hskip1pt}

\def\g{\mathfrak{g}}
\def\ga{\gamma}
\def\ge{\geqslant}

\def\glN{\mathfrak{gl}_{\ts N|N}}
\def\gr{\operatorname{gr}}
\def\grp{\operatorname{gr}^{\,\prime}}

\def\id{{\mathrm{id}}}

\def\lc{{\ts,\hskip1pt\ldots\ts,\ts}}
\def\le{\leqslant}

\def\ns{{\hskip-.5pt}}

\def\om{\omega}

\def\ot{\otimes}

\renewcommand\phi{\varphi}

\def\si{\sigma}

\def\q{\mathfrak{q}_{1}}
\def\qN{\mathfrak{q}_{N}}

\def\ts{{\hskip.5pt}}
\def\Tp{T^{\,\prime}}
\def\Tt{\widetilde{T}}

\def\U{\operatorname{U}(\ts\q\ns)}
\def\Un{\operatorname{U}(\ts\q\ns)^{\ts\ot\ts n}}
\def\UN{\operatorname{U}(\ts\qN\ns)}
\def\UNn{\operatorname{U}(\ts\qN\ns)^{\ts\ot\ts n}}

\def\Y{\operatorname{Y}(\ts\q\ns)}

\def\YN{\operatorname{Y}(\ts\qN\ns)}
\def\YNn{\operatorname{Y}(\ts\qN\ns)^{\ts\ot\ts n}}

\def\ZZ{\mathbb{Z}}

\begin{document}

\title{Quantum Berezinian for a Strange Lie Superalgebra}

\author{Maxim Nazarov\bigskip}

\affiliation{
Department of Mathematics, University of York, York YO10 5GH, United Kingdom}



\begin{abstract}
We introduce a new family of central elements of the Yangian 
of the queer Lie superalgebra $\mathfrak{q}_{1}{\hskip.5pt}$.
\end{abstract}

\maketitle


\section*{Introduction}

In this article we work over the complex field $\CC\,$.
The family of \textit{strange\/} Lie superalgebras consists of
the queer Lie superalgebras $\qN$
and periplectic Lie superalgebras
$\mathfrak{p}_N$ where $N$ is any positive integer.
Both $\qN$ and $\mathfrak{p}_N$ are
fixed point subalgebras of general linear Lie superalgebra $\glN$
relative to certain involutive automorphisms. 
For $\qN$ this automorphism is denoted
by $\pi\,$, see Section~\ref{sec:2}\,. 

Take the {\it twisted\/} polynomial current Lie superalgebra
\vspace{-2pt}
\begin{equation}
\label{g}
\g=\{\ts X(u)\in\glN[\ts u\ts]:\pi\ts(X(u))=X(-\ts u)\ts\}\,.
\vspace{-2pt}
\end{equation}
Then the Yangian $\YN$ is a deformation of
the universal enveloping algebra of $\g$
in the class of Hopf superalgebras. 

The Yangian $\YN$ has been discovered by the present author
by extending to $\qN$ the centralizer construction \cite{O} 
of the Yangian of the general linear Lie algebra $\mathfrak{gl}_{\ts N}\,$.
The resulting definition of $\YN$ was published in \cite{N2}
where the Yangian of the 
Lie superalgebra $\mathfrak{p}_N$ was also defined. 
The Yangian $\YN$ from \cite{N2} was further studied in \cite{N3}.
Details of the original centralizer construction of $\YN$ involving
the invariant theory of Lie superalgebras were later published in \cite{NS}.
There is no alternative definition~of the Yangian of $\mathfrak{p}_N$ 
however, other than that given in \cite{N2}.

Due to the centralizer construction of $\YN$ it appears in the theory of 
$W\!$-algebras. For any positive integer $M$ take
the finite $W$-algebra of ${\mathfrak{q}}_{\ts MN}$
defined by a non regular 
nilpotent odd element 
with the Jordan blocks of~size 
$M$ each. This $W\!$-algebra \cite{PS2} is a quotient of $\YN\,$.

The definition of the Yangian $\YN$ 
is stated in our Section \ref{sec:4}.
It is based on a new solution of the quantum Yang-Baxter equation \eqref{rrr}
given in \cite{N2}. This solution is a rational function
\eqref{R} of two variables $u\,,\ns v$ with values in the supercommutant in
$(\End\CN)^{\ot\ts2}$ of the image of $\qN\,$. 
Unlike all other rational solutions of the equation \eqref{rrr} known before
\cite{N2} it is {\it not\/} a function of only 
the difference $u-v$ of the variables. 
In Section \ref{sec:3} we prove that \eqref{R} satisfies \eqref{rrr}.
The proof was not published previously.

In our Sections \ref{sec:6} and \ref{sec:7}
we study in more detail the Yangian $\Y\,$. 
Take the finite $W\!$-algebra of $\qN$ defined by
any regular nilpotent odd element. 
This $W\!$-algebra~\cite{PS1} is a quotient of $\Y\,$.
Here we introduce a new family of central elements of $\Y\,$. 
Its generating function~$C(u)$ is a match to the generating function
of central elements~of the Yangian of 
$\mathfrak{gl}_{\,1|1}\,$, called the {quantum Berezinian\/} \cite{N1}.
We relate $C(u)$ to another generating function of central elements of $\Y\,$.
The latter is just the specialization~to $N=1$
of the generating function $Z(u)$ of central elements of $\YN$
given in \cite{N2}, and reviewed in our Section \ref{sec:5}.

{Thanks are to Evgeny Sklyanin for his generous help.}
\vspace{-2pt}

\newpage


\section{General conventions}
\label{sec:1}

We will use the following general conventions.
Let $\mathrm{A}$ and $\mathrm{B}$ be any two 
associative
$\ZZ_{\ts2}$-graded algebras. Their tensor product
$\mathrm{A}\ot\mathrm{B}$ is also
an associative $\ZZ_2$-graded algebra such that for any homogeneous
elements $X,X^\prime$ of $\mathrm{A}$ and $Y,Y^\prime$ of $\mathrm{B}$ we have
\begin{align*}
(X\ot Y)\ts (X^\prime\ot Y^\prime)&=X\ts X^\prime\ot Y\ts Y^\prime
\,(-1)^{\ts\deg X^\prime\deg Y},
\\
\deg\ts(X\ot Y)&=\deg X+\deg Y\ts.
\end{align*}
Furthermore, for any two $\ZZ_2$-graded modules
$U$ and $V$ over $\mathrm{A}$ and $\mathrm{B}$ respectively,
the vector space $U\ot V$ is also a $\ZZ_2$-graded module over 
$\mathrm{A}\ot\mathrm{B}$ such that for any homogeneous elements
$x\in U$ and $y\in V$
\begin{align}
\label{XY}
(X\ot Y)\ts (\ts x\ot y\ts )&=X\ts x\ot Y\ts y
\,(-1)^{\ts\deg x\,\deg Y},
\\
\label{xy}
\deg\ts(\ts x\ot y\ts)&=\deg x+\deg y\,.
\end{align}
As usual, a homomorphism $\al:\mathrm{A}\to\mathrm{B}$ is a linear map
such that $\al\ts(X\,X^\prime)=\al\ts(X)\,\al\ts(X^\prime)$ for all
$X,X^\prime\in\mathrm{A}\,$. However, an antihomomorphism
$\be:\mathrm{A}\to\mathrm{B}$ is a linear map
such that for all homogeneous elements $X,X^\prime\in\mathrm{A}$ 
\begin{equation*}
\be\ts(X\ts X^\prime\ts)=
\be\ts(X^\prime)\,\be\ts(X)\,(-1)^{\ts\deg X\deg X^\prime}.
\end{equation*}

Let $n$ be any positive integer.
If the algebra $\mathrm{A}$ is unital, let $\iota_{\ts p}$ be 
its embedding into the tensor product~$\mathrm{A}^{\ns\ot\ts n}$
as the $p\ts$-th tensor factor\ts:
\begin{equation*}
\iota_{\ts p}\ts(X)=1^{\ot\ts (p-1)}\ot X\ot1^{\ot\ts(n-p)}
\quad\text{for}\quad
p=1\lc n\,.
\end{equation*}
We will also employ various embeddings of 
$\mathrm{A}^{\ns\ot\ts m}$ to $\mathrm{A}^{\ns\ot\ts n}$
for $m=1\lc n$.
For any choice of $m$ pairwise distinct indices 
$p_1\lc p_m\in\{\ts1\lc n\ts\}$
and of an element $W$ of $\mathrm{A}^{\ns\ot\ts m}$ of the form
$W=X^{(1)}\ot\ldots\ot X^{(m)}$ we will denote
\begin{equation}
\label{Xpp}
W_{\ts p_1\ldots\ts p_m}=\ts
\iota_{\ts p_1}(X^{(1)})\ts\ldots\,\ts\iota_{\ts p_m}(X^{(m)})
\in\mathrm{A}^{\ns\ot\ts n}.
\end{equation}
We will extend the notation $W_{\ts p_1\ldots\ts p_m}$ to all elements
$W$ of $\mathrm{A}^{\ns\ot\ts m}$ by linearity.


\section{The queer Lie superalgebra}
\label{sec:2}

Let the indices $i\,,j$ run through $\,\pm\ts1\lc\pm N\ts$.
We will write $\bi=0$ if $i>0\,$, and $\bi=1$ if $i<0\,$.
Hence $\bi$ will take values in $\ZZ_{\ts2}\,$.  
Consider the $\ZZ_{\ts2}$-graded vector space $\CN\ts$.
Let $e_i\in\CN$ be an element of the standard basis.
The $\ZZ_{\ts2}$-grading on $\CN$ is defined by $\deg e_i=\bi\,$.

Let $E_{\ts ij}\in\End\CN$ be the standard matrix unit. 
It is defined by setting
$E_{\ts ij}\,e_k=\de_{\ts jk}\,e_i\,$. 
Then the associative algebra $\End\CN$
is $\ZZ_{\ts2}$-graded so that $\deg E_{\ts ij}=\bi+\ts\bj\,$.
Hence $\CN$ is a $\ZZ_2$-graded module over $\End\CN\,$. 
For any $n$ we can identify
the tensor product $(\End\CN)^{\ot\ts n}$ with the algebra
$\End((\CN)^{\ot\ts n})$ acting on the vector space $(\CN)^{\ot\ts n}$ 
by using the conventions \eqref{XY} and \eqref{xy}.
An involutive automorphism $\pi$ of $\End\CN$ is defined~by 
\begin{equation*}
\pi:E_{\ts ij}\mapsto E_{\,-i\ts,\ts-j}\,.
\end{equation*}

Consider the general linear Lie superalgebra $\glN\,$.
To avoid confusion, denote by $e_{\ts ij}$ the element of $\glN$
corresponding to $E_{\ts ij}\in\End\CN\,$.
Then $\deg e_{\ts ij}=\bi+\ts\bj\,$, 
\begin{equation*}
[\,e_{\ts ij}\,,e_{\ts kl}\,]=
\de_{jk}\,e_{\ts il}-
\de_{\ts li}\,e_{\ts kj}\,
{(-1)}^{\ts(\,\bi+\,\bj\,)(\ts\bk+\,\bl\,)}\,.
\end{equation*}
Therefore $\pi$ is also an involutive automorphism of 
$\glN\,$.

Now the {\it queer\/} Lie superalgebra $\qN$ is
the fixed point subalgebra of $\glN$ relative to
the automorphism $\pi\,$. This subalgebra is spanned by the elements
\begin{equation*}
f_{\ts ij}=e_{\ts ij}+\pi\ts(e_{\ts ij})=
e_{\ts ij}+e_{\ts-i\ts,\ts-j}\,.
\end{equation*}
In the Lie superalgebra $\qN$ we have $f_{\,-i\ts,\ts-j}=f_{\ts ij}$ and
\begin{gather*}
[\,f_{\ts ij}\,,f_{\ts kl}\,]=
\de_{jk}\,f_{\ts il}+\delta_{j,-k}\,f_{\ts-i,l}
\\ 
-\,(\,\de_{\ts li}\,f_{\ts kj}+\de_{-l,i}\,f_{\ts k,-j})
{(-1)}^{\ts(\,\bi+\,\bj\,)(\ts\bk+\,\bl\,)}\,.
\end{gather*}
Note that the elements $f_{\ts ij}$ with $i>0$ form a basis of $\qN\,$.

We will also work with the universal enveloping algebra $\UN\,$.
It was first studied in \cite{S}.
This is a $\ZZ_{\ts2}$-graded associative algebra generated
by the elements $f_{ij}$ with $\deg f_{\ts ij}=\bi+\ts\bj$   
and the same relations as above, where
the square brackets now stand for the supercommutator.

Notice that $\UN$ is a $\ZZ_{\ts2}$-graded Hopf algebra where
the counit homomorphism $\UN\to\CC\,$,
comultiplication homomorphism \text{$\UN\to\UN\ot\UN$}
and antipodal antihomomorphism $\UN\to\UN$
are defined by
$$
f_{\ts ij}\mapsto\de_{ij}\,,
\ \,
f_{\ts ij}\mapsto f_{\ts ij}\ot1+1\ot f_{\ts ij}
\ \ \text{and}\ \ 
f_{\ts ij}\mapsto-\,f_{\ts ij}\,.
$$

Let us consider in more detail the Lie superalgebra~$\q\,$.
We will choose the basis of $\q$ consisting of two elements 
\begin{gather*}
a=f_{11}=f_{\ts-1\ts,\ts-1}=e_{\ts 11}+e_{\ts-1\ts,\ts-1}\,,
\\
b=f_{1\ts,\ts-1}=f_{\ts-1\ts,\ts1}=e_{\ts 1\ts,-1}+e_{\ts-1\ts,\ts1}\,.
\end{gather*}
By the above general relations we get Lie brackets in $\q$
\begin{equation}
\label{q}
[\,a\,,a\,]=[\,a\,,b\,]=0
\ \ \text{and}\ \ 
[\,b\,,b\,]=2\,a\,.
\end{equation}
So $\U$ is the $\ZZ_{\ts2}$-graded associative algebra generated
by the elements $a$ and $b$ where $\deg a=0$ and $\deg b=1\,$.
The defining relations in $\U$ are the same \eqref{q} but
with the square brackets now meaning the supercommutator.
Hence the element $a$ of $\U$ is central and $b^{\ts2}=a\,$.
The element $a$ generates the centre of the superalgebra $\U\,$,
see \cite{NS} for the corresponding general result about $\UN\,$.


\section{The \textit{\textbf{R}}\ts-matrix}
\label{sec:3}

Take the element of the algebra $(\End\CN)^{\ot\ts2}$
\begin{equation*}
P=\sum_{i,j}\,E_{\ts ij}\ot E_{\ts ji}\,(-1)^{\,\bj}\ts.
\end{equation*}
It acts on the vector space $(\CN)^{\ts\ot\ts2}$ so that
$$
e_i\ot e_{j}\mapsto e_j\ot e_i\,{(-1)}^{\,\bi\ts\bj}\ts.
$$
We identify the algebra $(\End\CN)^{\ot\ts2}$ with the algebra 
$\End((\CN)^{\ts\ot\ts2})$ by using \eqref{XY}. Note that $P^{\ts2}=1$ and
$$
(\ts\pi\ot\pi\ts)(P)=-\ts P\,.
$$

Further, take the element of the algebra $(\End\CN)^{\ot\ts2}$ 
\begin{equation*}
Q=\sum_{i,j}\, E_{\,-i\ts,\ts-j}\ot E_{\ts ji}\,(-1)^{\,\bj}\ts.
\end{equation*}
Then we have the equalities
\begin{equation}
\label{pt}
Q=(\ts\pi\ot\id\,)(P)=(-\,\id\ot\pi\,)(P)\,.
\end{equation}
Note that by the above defintions of $P$ and $Q$ we have
\begin{equation}
\label{pq}
P\,Q+Q\,P=0
\quad\text{and}\quad
Q^{\ts2}=1\,.
\end{equation}

Now consider a function of complex variables $u\,,\ns v$
with values in the algebra $(\End\CN)^{\ot\ts2}$ 
\begin{equation}
\label{R}
R\ts(u\,,\ns v)=1-\frac{P}{u-v}+\frac{Q}{u+v}\,\,.
\end{equation}
By \eqref{pt} we have
\begin{align*}
(\ts\pi\ot1)(R\ts(u\,,\ns v))&=R\ts(-\ts u\,,v)\,,
\\[2pt]
(\ts1\ot\pi)(R\ts(u\,,\ns v))&=R\ts(u\,,-\ts v)\,.
\end{align*}
Furthermore, we have
\begin{equation*}
R\ts(u\ts,\ns v)\,R\ts(-\ts u\,,-\ts v)=
1-\frac{1}{(u-v)^{\ts2}}-\frac{1}{(u+v)^{\ts2}}\,\,.
\label{rr}
\end{equation*}
Indeed, due to the relation $P^{\ts2}=1$ and to \eqref{pq}
\begin{gather*}
\left(1-\frac{P}{u-v}+\frac{Q}{u+v}\right)
\left(1+\frac{P}{u-v}-\frac{Q}{u+v}\right)=
\\[4pt]
1-\frac{P^{\ts2}}{(u-v)^{\ts2}}+\frac{P\,Q+Q\,P}{(u-v)(u+v)}
-\frac{Q^{\ts2}}{(u+v)^{\ts2}}=
\\[4pt]
1-\frac{1}{(u-v)^{\ts2}}-\frac{1}{(u+v)^{\ts2}}\,\,.
\end{gather*}

Let us now verify that the function $R\ts(u\,,\ns v)$ 
obeys the \textit{Yang-Baxter equation} in 
$(\End\CN)^{\ot\ts 3}(\ts u,v,w\ts)$
\begin{gather}
\label{rrr}
R_{\ts12}(u\,,\ns v)\ts\ts R_{\ts13}(u\,,\ns w)\ts\ts R_{\ts23}(v\,,\ns w)=
\\[2pt]
\notag
R_{\ts23}(v\,,\ns w)\ts\ts R_{\ts13}(u\,,\ns w)\ts\ts R_{\ts12}(u\,,\ns v)\,.
\end{gather}

Using the definition \eqref{R},
the equality in \eqref{rrr} will follow from the relations in the algebra 
$(\End\CN)^{\ot\ts 3}$ below\ts:
\begin{gather}
\label{R1}
P_{\ts12}\,P_{\ts13}=P_{\ts23}\,P_{\ts12}=P_{\ts13}\,P_{\ts23}\,,
\\[4pt]
\label{R2}
P_{\ts13}\,P_{\ts12}=P_{\ts12}\,P_{\ts23}=P_{\ts23}\,P_{\ts13}\,,
\\[4pt]
\label{R3}
Q_{\ts12}\,Q_{\ts13}=P_{\ts23}\,Q_{\ts12}=Q_{\ts13}\,P_{\ts23}\,,
\\[4pt]
\label{R4}
Q_{\ts13}\,Q_{\ts12}=Q_{\ts12}\,P_{\ts23}=P_{\ts23}\,Q_{\ts13}\,,
\\[4pt]
\label{R5}
Q_{\ts12}\,P_{\ts13}=Q_{\ts23}\,Q_{\ts12}=-\,P_{\ts13}\,Q_{\ts23}\,,
\\[4pt]
\label{R6}
P_{\ts13}\,Q_{\ts12}=Q_{\ts12}\,Q_{\ts23}=-\,Q_{\ts23}\,P_{\ts13}\,,
\\[4pt]
\label{R7}
P_{\ts12}\,Q_{\ts13}=Q_{\ts23}\,P_{\ts12}=-\,Q_{\ts13}\,Q_{\ts23}\,,
\\[4pt]
\label{R8}
Q_{\ts13}\,P_{\ts12}=P_{\ts12}\,Q_{\ts23}=-\,Q_{\ts23}\,Q_{\ts13}\,,
\\[4pt]
\label{S1}
P_{\ts12}\,P_{\ts13}\,P_{\ts23}=P_{\ts23}\,P_{\ts13}\,P_{\ts12}\,,
\\[4pt]
\label{S6}
P_{\ts12}\,Q_{\ts13}\,Q_{\ts23}=Q_{\ts23}\,Q_{\ts13}\,P_{\ts12}\,,
\\[4pt]
\label{S7}
Q_{\ts12}\,Q_{\ts13}\,P_{\ts23}=P_{\ts23}\,Q_{\ts13}\,Q_{\ts12}\,,
\\[4pt]
\label{S2S3}
Q_{\ts12}\,P_{\ts13}\,Q_{\ts23}=Q_{\ts23}\,P_{\ts13}\,Q_{\ts12}\,,
\\[4pt]
\label{S4}
P_{\ts12}\,P_{\ts13}\,Q_{\ts23}=
P_{\ts23}\,Q_{\ts13}\,P_{\ts12}=
\\[4pt]
\notag
Q_{\ts12}\,P_{\ts13}\,P_{\ts23}=
Q_{\ts23}\,Q_{\ts13}\,Q_{\ts12}\,,
\\[4pt]
\label{S5}
Q_{\ts23}\,P_{\ts13}\,P_{\ts12}=
P_{\ts12}\,Q_{\ts13}\,P_{\ts23}=
\\[4pt]
\notag
P_{\ts23}\,P_{\ts13}\,Q_{\ts12}=
Q_{\ts12}\,Q_{\ts13}\,Q_{\ts23}\,.
\end{gather}

The relations \eqref{R1} and \eqref{R2}
are used with the identity 
\begin{equation*}
\frac1{u-v}\,\frac1{u-w}-
\frac1{u-v}\,\frac1{v-w}+
\frac1{u-w}\,\frac1{v-w}=0
\end{equation*}
which is easy to verify. 
The relations \eqref{R3} and \eqref{R4} are used with the identity
\begin{equation*}
\frac1{u+v}\,\frac1{u+w}+
\frac1{u+v}\,\frac1{v-w}-
\frac1{u+w}\,\frac1{v-w}=0
\end{equation*}
obtained from the previous one by changing the sign of~$u\,$.
The relations \eqref{R5}~and \eqref{R6} are used with the identity
\begin{equation*}
\frac1{u+v}\,\frac1{u-w}+\frac1{u+v}\,\frac1{v+w}-
\frac1{u-w}\,\frac1{v+w}=0
\end{equation*}
obtained from the previous one by changing the sign of~$w\,$.
The relations \eqref{R7}~and \eqref{R8} are used with the identity
\begin{equation*}
\frac1{u-v}\,\frac1{u+w}-\frac1{u-v}\,\frac1{v+w}+
\frac1{u+w}\,\frac1{v+w}=0
\end{equation*}
obtained from the previous one by changing the sign of~$u$
once again. Finally, the relations \eqref{S4} and \eqref{S5} are used 
along with another identity which is easy to verify\ts: 
\begin{align*}
\frac1{u-v}\,\frac1{u-w}\,\frac1{v+w}&-
\frac1{u-v}\,\frac1{u+w}\,\frac1{v-w}\,\ts+
\\[4pt]
\frac1{u+v}\,\frac1{u-w}\,\frac1{v-w}&-
\frac1{u+v}\,\frac1{u+w}\,\frac1{v+w}=0\,.
\end{align*}

Let us verify the relations \eqref{R1} to \eqref{R8}. 
The relations \eqref{R1} and \eqref{R2} follow from
the description of the action of $P$ on 
the vector space $(\CN)^{\ts\ot\ts2}$ given in the beginning of
this section. In turn, the relations \eqref{R3} to \eqref{R8} 
follow from \eqref{R1} and \eqref{R2} by using the observation below. 
Let
\begin{equation*}
H=\sum_{i}\,E_{\ts i,-i}\,(-1)^{\,\bi}\in\End\CN\,.
\end{equation*}
Then $Q=P\,(\ts H\ot H\ts)$ due to our
definitions of $P$ and $Q\,$. Note the equality
$H^{\ts2}=-1\ts$. Because $\deg H=1\,$, in the algebra 
$(\End\CN)^{\ot\ts 3}$ for any $p\neq q$ we also have 
$$
H_p\,H_q=-\,H_q\,H_p
$$
where we use the notation \eqref{Xpp} for $n=3$ and $m=1\,$.
We omit the details of verifying \eqref{R3} to \eqref{R8} in this fashion.

Next let us verify the relations \eqref{S1} to \eqref{S5}. 
It follows from the above mentioned description of the action of $P$ on 
$(\CN)^{\ts\ot\ts2}$ that either side of \eqref{S1} is equal 
to $P_{\ts13}\,$. In turn, the relations \eqref{S6} to \eqref{S5}
follow from \eqref{S1}. Here we again use our observation
involving the element $H\,$. In particular, either side of
\eqref{S2S3} is equal to $-\ts P_{\ts13}\,$. Thus
the function \eqref{R} obeys the equation \eqref{rrr}.


\section{The Yangian}
\label{sec:4}

The {\it Yangian\/}
of the Lie superalgebra $\qN$ is a complex associative
unital algebra $\YN$ with a 
set of generators 
\begin{equation*}
T^{\ts(r)}_{ij}
\ \,\text{where}\ \,
r=1,2,\,\ldots
\ \,\text{and}\ \,
i\,,j=\pm\ts1\lc\!\ns\pm\!N\ts.
\end{equation*}
The algebra $\YN$ is $\ZZ_{\ts2}$-graded so that
$\deg T_{ij}^{\ts(r)}=\bi+\bj$ for all indices $r\,$.
To write down defining relations for these
generators of 
$\YN$ we will use the formal power
series in $u^{\ts-1}$ with coefficients from $\YN$
\begin{equation*}
\label{3.0}
T_{ij}(u)=\de_{\ts ij}\cdot1+
T_{ij}^{\ts(1)}\ts u^{\ts-1}+T_{ij}^{\ts(2)}\ts u^{\ts-2}+\ldots\,.
\end{equation*}

Let us combine all these series into a single element
\begin{equation*}
T(u)=\sum_{i,j}\,E_{\ts ij}\ot T_{ij}(u)
\end{equation*}
of the algebra 
$(\End\CN)\ot\YN\ts[[u^{\ts-1}]]\,$.
Then we will impose the relation
$$
(\ts\pi\ot\id)\ts(\ts T(u))=T(-\ts u)\,.
$$
In terms of the series $T_{ij}(u)$ it means that for all $i$ and $j$ 
\begin{equation}
\label{pit}
T_{\ts-i\ts,\ts-j\ts}(u)=T_{ij}(-\ts u)\,.
\end{equation}
In terms of the generators $T^{\ts(r)}_{ij}$ it simply means that 
\begin{equation}
\label{pitr}
T^{\,(r)}_{\ts-i\ts,\ts-j\ts}=(-1)^r\,T^{\ts(r)}_{ij}\,.
\end{equation}

For any $n$ and any $p=1\lc n$ we will denote
\begin{equation*}
T_p(u)=(\ts\iota_p\ot\id)\ts(\ts T(u))
\end{equation*}
in the algebra $(\End\CN)^{\ot\ts n}\ot\YN\,[[u^{\ts-1}]]\,$.
By using this notation for $n=2\,$, the remaining defining relations of 
the algebra $\YN$ can be written as the single equation
\begin{gather}
\label{3.3}
(\ts R\ts(u\,,\ns v)\ot1\ts)\,\ts T_1(u)\,T_2(v)=
\\[2pt]
\notag
T_2(v)\,T_1(u)\,(\ts R\ts(u\,,\ns v)\ot1\ts)\,.
\end{gather}
By using the definition \eqref{R}, expanding the equation \eqref{3.3}
in the basis of $(\End\CN)^{\ot\ts2}$ consisting of the vectors
$$
E_{\ts ij}\ot E_{\ts kl}\,
(-1)^{\ts\,\bj\ts\bk\ts+\,\bj\ts\bl\,+\,\bk\ts\bl}
$$
with $i\,,j\,,k\,,l=\pm\ts1\lc\pm\!N$ yields the relations
\begin{gather}
\label{rttttr}
[\,T_{ij}(u)\ts,T_{kl}(v)\,]\,
(-1)^{\ts\,\bi\ts\bk\ts+\,\bi\ts\bl\,+\,\bk\ts\bl}=
\\[6pt]
\notag
\frac{\,T_{\ts kj}(u)\,T_{\ts il}(v)-T_{\ts kj}(v)\,T_{\ts il}(u)}{u-v}
\\[2pt]
\notag
-\,\frac{\,T_{\ts-k,\ts j}(u)\,T_{\ts-i,\ts l}(v)-
T_{\ts k,-j}(v)\,T_{\ts i,\ts -l}(u)}
{u+v}\,(-1)^{\,\bk+\,\bl}
\end{gather}
in $\YN\,[[u^{\ts-1},v^{\ts-1}]]\,$.
The square brackets above stand for the supercommutator.
The fraction in the second line of the display \eqref{rttttr} 
belongs to $\YN\,[[u^{\ts-1},v^{\ts-1}]]$ 
because its numerator vanishes at $u-v=0\,$.
The fraction in the third line of \eqref{rttttr} 
belongs to $\YN\,[[u^{\ts-1},v^{\ts-1}]]$ 
because its numerator vanishes at $u+v=0$
by the relations \eqref{pit}.

By comparing this definition of $\YN$ 
with the above relations in the algebra $\UN\,$, 
it is direct to verify that a homomorphism $\UN\to\YN$ 
can be defined by 
\begin{equation}
\label{inject}
f_{\ts ij}\mapsto-\,T^{\ts(1)}_{ji}\,(-1)^{\,\bi}\,.
\end{equation}
It is also straightforward to verify that 
a homomorphism $\YN\to\UN$ can be defined by
\begin{equation}
\label{surject}
T_{ij}(u)\mapsto\de_{\ts ij}-f_{ji}\,u^{\ts-1}\,(-1)^{\,\bj}\ts.
\end{equation}
The homomorphism \eqref{surject} is clearly surjective. 
Note that the composition of \eqref{inject} with \eqref{surject}
is just the identity map $\UN\to\UN\,$. 
This implies that 
the homomorphism \eqref{inject} is \text{injective}.

Further, it follows from our definition of $\YN$ that
an antiautomorphism of $\YN$ can be defined by mapping
\begin{equation}
\label{inverse}
T_{ij}(u)\mapsto\Tt_{ij}(u)
\end{equation} 
where the series $\Tt_{ij}(u)\in\YN[[u^{\ts-1}]]$ is defined by
\begin{equation}
\label{ttu}
T(u)^{-1}=\sum_{i,j}\,E_{\ts ij}\ot\Tt_{ij}(u)\,.
\end{equation}
Indeed, by dividing \eqref{3.3} on the left and right by
$T_2(u)$ and then by $T_1(u)$ we get the relation
\begin{gather*}
(\ts R\ts(u\,,\ns v)\ot1\ts)\,\ts T_2(v)^{-1}\,T_1(u)^{-1}=
\\
\notag
T_1(u)^{-1}\,T_2(v)^{-1}\,(\ts R\ts(u\,,\ns v)\ot1\ts)\,.
\end{gather*}
Comparing this with \eqref{3.3}
verifies the antiautomorphism property of the map \eqref{inverse},
see also the relations \eqref{pit}.

It also follows from \eqref{pit} and \eqref{ttu} that for all $i$ and $j$ 
\begin{equation}
\label{pitt}
\Tt_{\,-i\ts,\ts-j\ts}(u)=\Tt_{ij}(-\ts u)\,.
\end{equation}

There is a natural Hopf algebra structure on $\YN\,$. 
A coassociative comultiplication homomorphism 
$$
\De:\YN\to\YN\ot\YN
$$ 
is defined by
\begin{equation*}
\De:T_{ij}(u)\,\mapsto\,
\sum_{k}\,T_{ik}(u)\ot T_{kj}(u)\,
{(-1)}^{\ts(\ts\bi\ts+\,\bk\ts)(\ts\bj\ts+\,\bk\ts)}
\end{equation*}
where the tensor product is over the subalgebra $\CC[[u^{-1}]]$
of $\YN\ts[[u^{-1}]]\,$. Furthermore the counit homomorphism 
$\YN\to\CC$ is defined by mapping $T_{ij}(u)\mapsto\de_{\ts ij}\,$. 
The antipodal map $\YN\to\YN$ is the antiautomorphism \eqref{inverse}. 
Justification of all these definitions is standard \cite{N3}.

The antipodal map of any Hopf algebra is
a coalgebra antihomomorphism as well. Hence for any indices $i$~and~$j$
\begin{equation}
\label{Det}
\De:\Tt_{ij}(u)\,\mapsto\,
\sum_{k}\,\Tt_{kj}(u)\ot\Tt_{ik}(u)\,.
\end{equation}

Note that \eqref{inject} is a homomorphism 
of $\ZZ_{\ts2}$-graded Hopf algebras $\UN\to\YN$.
But \eqref{surject} is a homomorphism of 
$\ZZ_{\ts2}$-graded associative algebras
$\YN\to\UN$ only, \textit{not\/} a homomorphism of Hopf algebras.

We can naturally define two ascending $\ZZ\ts$-filtrations 
on the algebra $\YN\,$. The first $\ZZ\ts$-filtration 
is defined by setting to $r$ the degree of $T^{\ts(r)}_{ij}$ 
for every $i$ and $j\,$.
Consider the corresponding $\ZZ\ts$-graded algebra $\gr\YN\,$.
It is also $\ZZ_2\ts$-graded. 
It follows from \eqref{rttttr}
that the algebra $\gr\YN$ is supercommutative.
By \cite[Corollary 2.4]{N3} the elements corresponding to
$T^{\ts(r)}_{ij}$ with $i>0$ are free generators 
of this supercommutative algebra.
Their freeness will also follow from
the argument at the end of this section.

The second $\ZZ\ts$-filtration on the algebra $\YN$ 
is defined by setting the degree of $T^{\ts(r)}_{ij}$
to $r-1\,$. Let $\grp\YN$ be the corresponding $\ZZ\ts$-graded algebra.
It is $\ZZ_2\ts$-graded too.
Let $t^{\ts(r)}_{\ts ij}$ be the element of $\grp\YN$
defined by $T^{\ts(r)}_{ij}$.~So
\begin{equation*}
t^{\,(r)}_{\ts-i\ts,\ts-j\ts}=(-1)^r\,t^{\ts(r)}_{\ts ij}
\end{equation*}
by \eqref{pitr}.
For $r\ts,\ns s\ge1$ by taking coefficients at $u^{\ts-r}\ts v^{\ts-s}$
in \eqref{rttttr} we get the supercommutation relations in $\grp\YN$
\begin{gather*}
[\,\,t^{\ts(r)}_{\ts ij},\ts t^{\ts(s)}_{\ts kl}\,]\,
(-1)^{\ts\,\bi\ts\bk\ts+\,\bi\ts\bl\,+\,\bk\ts\bl}=
\\[2pt]
\de_{\ts kj}\,t^{\,(r+s-1)}_{\ts il}-t^{\,(r+s-1)}_{\ts kj}\,\de_{\ts il}\ +
\\[2pt]
(\,\de_{\ts-k,\ts j}\,t^{\,(r+s-1)}_{\ts-i,\ts l}-
t^{\,(r+s-1)}_{\ts k,-j}\,\de_{\ts i,\ts -l}\,\ts)
\,(-1)^{\,\bk+\,\bl+\,r}\,.
\end{gather*}
These imply that for the Lie superalgebra \eqref{g} 
a surjective homomorphism $\operatorname{U}(\ts\g\ts)\to\grp\YN$
is defined by mapping
\begin{equation}
\label{get}
e_{\ts ij}\,u^{\ts r-1}+e_{\ts-i,-j}\,(-\ts u)^{\ts r-1}
\mapsto
-\,t^{\,(r)}_{\ts ji}\,(-1)^{\,\bi}\,.
\end{equation}
By \cite[Theorem 2.3]{N3} this homomorphism is injective too.
The injectivity will also follow from
the argument below.

\newpage

Denote by $\ga_{\ts n}$ the homomorphism $\YN\to\UNn$
defined by using the
comultiplication~$\YN\to\YNn$ first, 
and then applying the homomorphism \eqref{surject}
to each tensor factor of $\YNn\,$.
Let us prove that the kernels of all the homomorphisms $\ga_{\ts n}$ 
with $n=1,2,\,\ldots$ have zero intersection.
We will follow \cite{G}
where the Yangian of the general linear
Lie superalgebra $\mathfrak{gl}_{\ts M|N}$ was considered.

The algebra $\UNn$ is generated by the elements
\begin{equation*}
\iota_{\ts p}\ts(\ts f_{\ts ij}\ts)
\ \,\text{where}\ \,
p=1\lc n
\ \,\text{and}\ \,
i\,,j=\pm\ts1\lc\!\ns\pm\!N\ts.
\end{equation*}
Here we use the notation of Section \ref{sec:1} with $\mathrm{A}=\UN\,$. 
Define an ascending $\ZZ\ts$-filtration on the algebra 
$\UNn$ in the standard way, that is
by setting to $1$ the degrees of all the above generators.
Consider the corresponding $\ZZ\ts$-graded algebra $\gr\UNn\,$.
It is also $\ZZ_2\ts$-graded, and then supercommutative.
Let $x_{\ts ij}^{\ts(p)}$ be the elements of this algebra, 
corresponding to the above displayed generators of $\UNn\,$.
Note that for any indices $i$ and $j$ we have
\begin{equation}
\label{xminus}
x_{\ts-i\ts,\ts-j\ts}^{\ts(\ts p)}=\,x_{\ts ij}^{\ts(\ts p)}\,.
\end{equation}
Because of the Poincar\'e\ts-Birkhoff\ts-Witt theorem for the Lie superalgebra 
$\qN$ the elements $x_{\ts ij}^{\ts(\ts p)}$ with $i>0$
are free generators of the supercommutative
algebra $\gr\UNn\,$.

By the definition of comultiplication on $\YN$ our 
$\ga_{\ts n}$ maps the series
$\,T_{ij}(u)$ to $(-1)^{\,\bi\ts\bj\,+\,\bj}$ times
the sum over
$k_1\lc k_{\ts n-1}=\pm\ts1\lc\!\ns\pm\!N$ of the tensor products 
\begin{align*}
(\,\de_{\ts i\ts k_1}&\!-f_{\,k_1i}\,
u^{\ts-1}\ts(-1)^{\,\bi\ts\bk_{\!1}})
\ \otimes
\\
(\,\de_{\ts k_1\ns k_2}&\!-f_{\,k_2k_1}\,
u^{\ts-1}\ts(-1)^{\,\bk_{\!1}\bk_{\!2}}\ts)
\ \otimes
\\
&\hspace{22pt}\vdots
\\[-2pt]
(\,\de_{\ts k_{\ts n-2}\ts k_{\ts n-1}}&\!-f_{\,k_{\ts n-1}k_{\ts n-2}}\,
u^{\ts-1}\ts(-1)^{\,\bk_{\!n-2}\,\bk_{\!n-1}}\ts)
\ \otimes
\\
(\,\de_{\ts k_{\ts n-1}\ts j}&\!-f_{\ts j\ts k_{\ts n-1}}\,
u^{\ts-1}\ts(-1)^{\,\bk_{\!n-1}\,\bj}\,)
\end{align*}
where we also used the definition \eqref{surject}.
Hence $T^{\ts(r)}_{ij}$ with $r\le n$ gets sent by 
$\ga_{\ts n}$ to $(-1)^{\,\bi\ts\bj\,+\,\bj\,+\,r}$ times
the sum over 
$k_1\lc k_{\ts r-1}=\pm\ts1\lc\!\pm\!N$ and
$1\le p_1<\ldots<p_{\ts r}\le n$ of the products in $\UNn$
\begin{gather*}
\iota_{\ts p_1}(\ts f_{\,k_1i}\ts)\,\ts
\iota_{\ts p_2}(\ts f_{\,k_2k_1})
\,\ldots\,
\iota_{\ts p_{\ts r-1}}(\ts f_{\,k_{\ts r-1}k_{\ts r-2}}\ts)\,\ts
\iota_{\ts p_{\ts r}}(\ts f_{\,j\ts k_{\ts r-1}})
\\[4pt]
\times\,(-1)^{\,\bi\ts\bk_{\!1}\ts+\,\bk_{\!1}\bk_{\!2}\,+\,\ldots\,+\,
\bk_{\!r-2}\,\bk_{\!r-1}\ts+\,\bk_{\!r-1}\,\bj}
\,.
\\[-16pt]
\end{gather*}
If $r>n$ then $T^{\ts(r)}_{ij}$ is annihilated by $\ga_{\ts n}\,$.
Notice that $\ga_{\ts n}$ is also a homomorphism of 
$\ZZ\ts$-filtered algebras relative to the first filtration on $\YN\,$.

The element of the algebra $\gr\UNn$
corresponding to the last displayed product in $\UNn$ is by definition
\begin{gather}
\label{xxxx}
x_{\ts k_1i}^{\,(\ts p_1)}\,
x_{\ts k_2k_1}^{\,(\ts p_2)}\,
\ldots\,\ts
x_{\ts k_{\ts r-1}k_{\ts r-2}}^{\,(\ts p_{\ts r-1})}\,
x_{\ts j\ts k_{\ts r-1}}^{\,(\ts p_{\ts r})}\,\times
\\[4pt]
\notag
(-1)^{\,\bi\ts\bk_{\!1}\ts+\,\bk_{\!1}\bk_{\!2}\,+\,\ldots\,+\,
\bk_{\!r-2}\,\bk_{\!r-1}\ts+\,\bk_{\!r-1}\,\bj}
\,.
\\[-16pt]
\notag
\end{gather}
Let $y_{\ts ij}^{\ts(r)}$ be the sum over all
$k_1\lc k_{\ts r-1}=\pm\ts1\lc\!\pm\ns N$ and all
$1\le p_1<\ldots<p_{\ts r}\le n$
of the products \eqref{xxxx} in the algebra $\gr\UNn$
multiplied by $(-1)^{\,\bi\ts\bj\,+\,\bj}\,$. 
We have
$$
y_{\ts-i\ts,\ts-j\ts}^{\ts(r)}=(-1)^{\ts r}\,y_{\ts ij}^{\ts(r)}\,.
$$

We can also take the element of the $\ZZ\ts$-graded algebra
$\gr\YN$ corresponding to $(-1)^{\ts r}\,T^{\ts(r)}_{ij}\,$.
Its image relative to the homomorphism $\gr\YN\to\gr\UNn$ 
defined by $\ga_{\ts n}$ coincides with $y_{\ts ij}^{\ts(r)}\ts$.
But we do not need this fact.

We will prove that the supercommutative monomials in the 
elements $y_{\ts ij}^{\ts(r)}$ with $i>0$ and $r\le n$
are all linearly independent. So
the kernels of the homomorphisms $\ga_{\ts n}$ 
with $n=1,2,\,\ldots$ will have zero intersection.
Moreover, the freeness property of the supercommutative algebra $\gr\YN$
stated above will then follow too. Furthermore,
the injectivity of homomorphism \eqref{get} follows
from linear independence of those monomials for every $n\,$.

Let $i=1\lc N$ and $j=\pm\ts1\lc\!\pm\!N$.
Fix any total ordering of the triples $(\ts i\,,j\,,r\ts)$ where $r=1\lc n\,$.
Using this ordering, form a matrix of the left superderivatives
\begin{equation}
\label{der}
\partial\,y_{\ts ij}^{\ts(r)}/\,\partial\,x_{\ts kl}^{\ts(\ts p)}
\end{equation}
where the triples $(\ts k\,,l\,,p\ts)$ range over the same
ordered set as
the triples $(\ts i\,,j\,,r\ts)\,$. Fix complex
numbers $x_{\ts 1}\lc x_{\ts n}$ so that $x_{\ts r}\ns\pm x_{\ts p}\neq0$ 
for all $r<p\,$. Due to freeness 
of the supercommutative algebra $\gr\UNn$ we can specialize
\begin{equation}
\label{spec}
x_{\ts kl}^{\ts(p)}=\ts x_{\ts p}\,\de_{\ts kl}
\end{equation}
in the matrix of superderivatives \eqref{der}.
It suffices to show that
the determinant of the specialized matrix is not zero.

For $r\ge1$ take the {\it elementary} symmetric polynomial
$$
\si_{\ts r}(\ts x_{\ts 1}\lc x_{\ts n})=\sum_{p_1<\ldots<p_{\ts r}}
x_{\ts p_1}\ns\ldots\ts x_{\ts p_r}\,.
$$
We will assume that $\si_{\ts0}(\ts x_{\ts 1}\lc x_{\ts n})=1\,$.
If $j>0\,$, then
the specialization of superderivative \eqref{der} to \eqref{spec}~equals
$$
\si_{\ts r-1}\ts(\ts x_{\ts 1}\lc x_{\ts p-1}\,,x_{p+1}\lc x_{\ts n})\,
\de_{\ts il}\,\de_{\ts kj}\,\ts.
$$
If $j<0\,$, then
the specialization of \eqref{der} to \eqref{spec}~equals
$$
-\,\si_{\ts r-1}\ts(\ts x_{\ts 1}\lc x_{\ts p-1}\,,
-\,x_{p+1}\lc\!\ns-\ns x_{\ts n})
\,
\de_{\ts i,\ts -l}\,\de_{\ts k,-j}\ts\,.
$$
Here we used \eqref{xminus} and the condition that $i\,,k>0$ in \eqref{der}. 

A detailed calculation from the proof of \cite[Theorem~1]{G}
shows that the determinant of the matrix formed by
$$
\si_{\ts r-1}\ts(\ts x_{\ts 1}\lc x_{\ts p-1}\,,x_{p+1}\lc x_{\ts n})
$$
with $r\ts,\ts p=1\lc n$ is equal to the product
\begin{equation*}
\prod_{r<p}\,(\ts x_{\ts r}-x_{\ts p}\ts)\,.
\end{equation*}
Similarly, the determinant of the matrix formed by
\begin{equation}
\label{gmat}
\si_{\ts r-1}\ts(\ts x_{\ts 1}\lc x_{\ts p-1}\,,
-\,x_{p+1}\lc\!\ns-\ns x_{\ts n})
\end{equation}
with $r\ts,\ts p=1\lc n$ is equal to the product
$$
\prod_{r<p}\,(\ts x_{\ts r}+x_{\ts p}\ts)\,.
$$
One reduces the latter calculation by taking differences of
adjacent columns of the matrix of \eqref{gmat}.
Both products are not zero due to our choice of the numbers 
$x_{\ts 1}\lc x_{\ts n}\,$.
Hence the determinant of the matrix of \eqref{der} is not zero.


\section{The Centre}
\label{sec:5}

There is a natural family of central elements of $\YN\,$.
To define it let us consider the antiautomorphism $\tau$ of the 
$\ZZ_{\ts2}$-graded associative algebra $\End\CN$ defined by
\begin{equation*}
\tau:E_{\ts ij}\mapsto E_{\ts ji}\,{(-1)}^{\,\bi\ts\bj\ts+\,\bi}\,.
\end{equation*}
Take the element of the algebra $(\End\CN)^{\ot\ts2}$ 
\begin{equation*}
K=\sum_{i,j}\, E_{\ts ij}\ot E_{\ts ij}\,(-1)^{\,\bi\ts\bj}\ts.
\end{equation*}
Then we have the equalities 
\begin{equation}
\label{K}
K=(\ts\tau\ot\id)(P)=(\ts\id\ot\tau)(P)\,.
\end{equation}
Note that the image of the action of $K$
on the vector space $(\CN)^{\ts\ot\ts2}$ is one dimensional.
This image is spanned by 
$$
\sum_{i}\,e_i\ot e_{i}\,.
$$
Here we again identify the algebra $(\End\CN)^{\ot\ts2}$ with 
$\End((\CN)^{\ts\ot\ts2})$ by using \eqref{XY}. Further, take the element
$$
L=\sum_{i,j}\,E_{\,-i\ts,\ts-j}\ot E_{\ts ij}\,(-1)^{\,\bi\ts\bj}\ts.
$$
Similarly to \eqref{K} we have the equalities in $(\End\CN)^{\ot\ts2}$
\begin{equation}
\label{L}
L=(\ts\tau\ot\id)(Q)=(\ts\id\ot\tau)(Q)\,.
\end{equation}
The image of the action of $L$ on $(\CN)^{\ts\ot\ts2}$ is again 
one dimensional, and spanned by the vector
$$
\sum_{i}\,e_i\ot e_{-\ts i}\,(-1)^{\,\bi}\,.
$$

Now consider a function of complex variables $u\,,\ns v$
with values in the algebra $(\End\CN)^{\ot\ts2}$ 
$$
S\ts(u\,,\ns v)=1-\frac{K}{u-v}+\frac{L}{u+v}\,\,.
$$
Then due to \eqref{R} and to \eqref{K},\eqref{L} we have the equalities
$$
S\ts(u\,,\ns v)=
(\ts\tau\ot\id)(R\ts(u\,,\ns v))=(\ts\id\ot\tau)(R\ts(u\,,\ns v))\,.
$$
Note that by the above defintions of $K$ and $L$ we have
\begin{equation*}
K\,L=L\,K=0
\quad\text{and}\quad
K^{\ts2}=L^{\ts2}=0\,.
\end{equation*}
These equalities imply that
\begin{equation}
\label{ss}
S\ts(u\ts,\ns v)\,S\ts(-\ts u\,,-\ts v)=1\,.
\end{equation}

We will use the notation 
$$
\Tp(u)=(\ts\tau\ot\id\ts)\ts(\ts T(u)^{-1}))\,.
$$
Let us now divide \eqref{3.3} on the left and right by
$T_2(u)$ and apply to the resulting relation in the algebra 
$$
(\End\CN)^{\ot\ts 2}\ot\YN\,[[u^{\ts-1},v^{\ts-1}]]
\vspace{-4pt}
$$

\newpage

\noindent
the antiautomorphism $\tau$ relative to 
to the second tensor factor $\End\CN\,$.
We get the relation
\begin{gather}
\label{3.333}
(\ts S\ts(-\ts u\,,-\ts v)\ot1\ts)\,\ts T_1(u)\,\Tp_2(v)=
\\[2pt]
\notag
\Tp_2(v)\,T_1(u)\,(\ts S\ts(-\ts u\,,-\ts v)\ot1\ts)
\end{gather}
where we also used the equality \eqref{ss}.
Next let us multiply the relation
\eqref{3.333} by $v-u$ and then set $v=u\,$. We get
\begin{equation}
\label{ktt}
(\ts K\ot1\ts)\,\ts T_1(u)\,\Tp_2(u)=
\Tp_2(u)\,T_1(u)\,(\ts K\ot1\ts)\,.
\end{equation}

Because the image of the action of $K$ on 
$(\CN)^{\ts\ot\ts2}$ is one dimensional,
either side of the relation \eqref{ktt} equals $K\ot Z(u)$
for some series
$
Z(u)\in\YN\,[[u^{\ts-1}]]\,.
$
By using the definition of $K$ and expanding \eqref{ktt} we get
\begin{align}
\label{zij}
&\sum_k\,T_{ki}(u)\,\Tt_{jk}(u)=Z(u)\,\de_{ij}\,,
\\
\notag
&\sum_k\,\Tt_{jk}(u)\,T_{ki}(u)=Z(u)\,\de_{ij}\,.
\end{align}

The relations \eqref{pit} now imply that $Z(u)=Z(-\ts u)\,$. So
\begin{equation*}
Z(u)=1+Z_{\ts 2}\ts u^{-2}+Z_{\ts 4}\ts u^{-4}+\ldots
\end{equation*}
for some elements $Z_{\ts 2}\,,Z_{\ts 4}\,,\ts\ldots\in\YN$
of $\ZZ_{\ts2}$-degree $0\,$. By \cite[Proposition 3.1]{N3}
all these elements are central in $\YN\,$. 
The centrality of any $X\in\YN$ means that the supercommutator
$[\ts X,Y\ts]=0$ for every $Y\in\YN\,$. 
By \cite[Proposition 3.5]{N3}
for $r\ge1$ the element of the 
algebra $\grp\YN$ corresponding to $Z_{\ts 2\ts r}\in\YN$ is
$(2r-1)$ times
\begin{equation}
\label{zgrad}
\sum_{i}\,\,t^{\ts(\ts 2\ts r-1)}_{\ts ii}\,(-1)^{\,\bi}\,.
\end{equation}
Via the isomorphism $\operatorname{U}(\ts\g\ts)\to\grp\YN$
defined by \eqref{get} the element \eqref{zgrad} corresponds to
\begin{equation}
\label{tgrad}
-\,\,\sum_{i}\,\,
(\,e_{\ts ii}+e_{\ts-i,-i}\,)\,u^{\ts 2\ts r-2}\in\g\,.
\end{equation}
By \cite[Proposition 3.6]{N3} the elements \eqref{tgrad} with 
$r=1,2,\,\ldots$ freely generate the centre of $\operatorname{U}(\ts\g\ts)\,$.
Hence the elements $Z_{\ts 2}\,,Z_{\ts 4}\,,\ts\ldots$
freely generate the centre of $\YN\,$.

Our $Z(u)$
is also comultiplicative for $\YN\,$, that is
\begin{equation}
\label{zz}
\De:Z(u)\mapsto Z(u)\ot Z(u)\,.
\end{equation}
Indeed, by setting $j=i$ in \eqref{zij} and then employing~\eqref{Det},
the comultiplication maps $Z(u)$ to 
\begin{gather*}
\sum_{h,k,l}\ 
(\,T_{kl}(u)\ot T_{li}(u))\,(\,\Tt_{\ts hk}(u)\ot\Tt_{ih}(u))
\\[-8pt]
\times\,
{(-1)}^{\ts(\ts\bi\ts+\,\bl\ts)(\ts\bk\ts+\,\bl\ts)}=
\\[2pt]
\sum_{h,k,l}\ 
(\,T_{kl}(u)\,\Tt_{\ts hk}(u))\ot
(\,T_{li}(u))\,\Tt_{ih}(u))
\\[-8pt]
\times\,
{(-1)}^{\ts(\ts\bi\ts+\,\bl\ts)(\ts\bh\ts+\,\bl\ts)}=
\\[2pt]
\sum_{h,l}\ 
(\ts Z(u)\,\de_{\ts hl}\ts)\ot
(\,T_{li}(u))\,\Tt_{ih}(u))\,
{(-1)}^{\ts(\ts\bi\ts+\,\bl\ts)(\ts\bh\ts+\,\bl\ts)}
\end{gather*}
which is equal to the right hand side of \eqref{zz} as we stated.
Here we used the relations \eqref{zij} again.

\newpage

Notice that $Z(u)\mapsto1$ by the counit map $\YN\to\CC\,$.
Due to the axioms of a Hopf algebra,
it now follows from \eqref{zz}
that $Z(u)\mapsto Z(u)^{-1}$ under the antipodal map. 
The square of the antipodal map is always a homomorphism 
of associative algebras. By \cite[Proposition 3.2]{N3}
under this homomorphism of $\YN$ for any indices $i$ and $j$ 
$$
T_{ij}(u)\mapsto Z(u)^{-1}\,T_{ij}(u)\,.
$$


\section{The Case of \textit{\textbf{N}}\,=\,1}
\label{sec:6}

Let us now consider in more detail the Yangian $\Y\,$. 
For short we will denote
\begin{equation*}
A(u)=T_{11}(u)
\ \,\text{and}\ \,
B(u)=T_{1\ts,\ts-1}(u)\,.
\end{equation*}
The coefficients of the series $A(u)$ and $B(u)$ in $\Y$ are
of $\ZZ_{\ts2}$-degrees $0$ and $1$ respectively. 
It follows from \eqref{pit}
that the algebra $\Y$ is generated by these coefficients.

By \eqref{rttttr}, the supercommutation relations below define 
the Yangian $\Y$
as an associative $\ZZ_{\ts2}$-graded algebra\ts:
\begin{gather}
\label{D1}
[\,A(u)\ts,A(v)\,]=
\frac{\,A(u)\,A(v)-A(v)\,A(u)}{u-v}
\\[2pt]
\notag
-\,\frac{\,B(-\ts u)\,B(-\ts v)-B(v)\,B(u)}{u+v}\,\,,
\\[6pt]
\label{D2}
[\,A(u)\ts,B(v)\,]=
\frac{\,A(u)\,B(v)-A(v)\,B(u)}{u-v}
\\[2pt]
\notag
+\,\frac{\,B(-\ts u)\,A(-\ts v)-B(v)\,A(u)}{u+v}\,\,,
\\[6pt]
\label{D3}
[\,B(u)\ts,A(v)\,]=
\frac{\,B(u)\,A(v)-B(v)\,A(u)}{u-v}
\\[2pt]
\notag
-\,\frac{\,A(-\ts u)\,B(-\ts v)-A(v)\,B(u)}{u+v}\,\,,
\\[6pt]
\label{D4}
[\,B(u)\ts,B(v)\,]=
\frac{\,B(u)\,B(v)-B(v)\,B(u)}{u-v}
\\[2pt]
\notag
+\,\frac{\,A(-\ts u)\,A(-\ts v)-A(v)\,A(u)}{u+v}\,\,.
\end{gather}

By our definitions, the comultiplication on $\Y$ maps
\begin{align}
\label{dea}
A(u)&\mapsto A(u)\ot A(u)-B(u)\ot B(-\ts u)\,,
\\[4pt]
\label{deb}
B(u)&\mapsto A(u)\ot B(u)+B(u)\ot A(-\ts u)\,.
\end{align}

Furthermore, let us denote
\begin{equation*}
\At(u)=\Tt_{11}(u)
\ \,\text{and}\ \,
\Bt(u)=\Tt_{1\ts,\ts-1}(u)\,.
\end{equation*}
Hence $\At(u)$ and $\Bt(u)$ are respectively the images of $A(u)$ and $B(u)$
by the antiautomorphism \eqref{inverse} of $\Y\,$.
Due to \eqref{pitt} and to \eqref{Det}, the comultiplication on $\Y$ maps
\begin{align}
\label{deat}
\At(u)\mapsto\At(u)\ot\At(u)+\Bt(-\ts u)\ot\Bt(u)\,,
\\[4pt]
\label{debt}
\Bt(u)\mapsto\Bt(u)\ot\At(u)+\At(-\ts u)\ot\Bt(u)\,.
\end{align}

Consider the homomorphism $\Y\to\U$ 
defined by \eqref{surject}. It maps
\begin{equation}
\label{abu}
A(u)\mapsto\frac{u-a}u
\,\ \ \text{and}\ \ 
B(u)\mapsto 
\frac{\,b\,}u
\,\,.
\end{equation}

By the definition \eqref{ttu} we have two equations below\ts:
\begin{gather}
\label{aabb}
A(u)\,\At(u)-B(u)\,\Bt(-\ts u)=1\,,
\\[2pt]
\label{baab}
B(-\ts u)\,\At(u)+A(-\ts u)\,\Bt(-\ts u)=0\,.
\end{gather}
These two equations determine $\At(u)$ and $\Bt(-\ts u)$ uniquely by
$A(u),B(u)$ and $A(-\ts u),B(-\ts u)\,$. 
Using these equations along with~\eqref{abu},
the homomorphism 
\eqref{surject} for $N=1$ maps
\begin{align}
\label{tau}
\At(u)&\mapsto\frac{(u+a)\,u}{u^{\ts2}-a^{\ts2}-a}\,\,,
\\[2pt]
\label{tbu}
\Bt(-\ts u)&\mapsto\frac{b\,u}{u^{\ts2}-a^{\ts2}-a}\,\,.
\end{align}
We also employ the centrality of $a$ and the relation $b^{\ts2}=a$ in $\U\,$,
but omit the details of this direct calculation.

For $N=1$ by setting $i=j=1$ in \eqref{zij} we obtain
\begin{equation*}
Z(u)=A(u)\,\At(u)+B(-\ts u)\,\Bt(u)\,.
\end{equation*}
By \eqref{abu},\eqref{tau},\eqref{tbu}
the homomorphism \eqref{surject} maps $Z(u)$ to
\begin{gather*}
\frac{u-a}u\,\frac{(u+a)\,u}{u^{\ts2}-a^{\ts2}-a}
-\frac{\,b\,}u\,\frac{-\,b\,u}{u^{\ts2}-a^{\ts2}-a}=
\\[4pt]
\frac{u^{\ts2}-a^{\ts2}}{u^{\ts2}-a^{\ts2}-a}
+\frac{b^{2\ts}}{u^{\ts2}-a^{\ts2}-a}=
\frac{u^{\ts2}-a^{\ts2}+a}{u^{\ts2}-a^{\ts2}-a}\,\,.
\end{gather*}


\section{The Quantum Berezinian}
\label{sec:7}

In this section we will introduce a family of generators 
of the centre of $\Y\,$, different from the family provided 
for $N=1$ by the coefficients of the series $Z(u)\,$. Denote
\begin{equation}
\label{cudu}
C(u)=A(u)\,\At(-\ts u)
\ \ \text{and}\ \ 
D(u)=B(u)\,\Bt(u)\,.
\end{equation}
The coefficients of these two series are of $\ZZ_2\ts$-degree zero.
The series $C(u)$ will be called the {\it quantum Berezinian}~for the Yangian
$\Y\,$. To justify this terminology, consider
the $\ZZ\ts$-graded algebra $\gr\Y\,$.
Take the image of $C(u)$ in the
supercommutative algebra $(\gr\Y)\ts[[u^{\ts-1}]]\,$.
The relations \eqref{aabb} and \eqref{baab} imply that the matrix
\begin{equation}
\label{first}
\begin{bmatrix}
\,T_{11}(u)&\!\!-\,T_{1\ts,\ts-1}(u)\,
\\[2pt]
\,T_{\ts-1,1}(u)&T_{\ts-1,-1}(u)\,
\end{bmatrix}
=
\begin{bmatrix}
\,A(u)&\!\!-\ts B(u)\,
\\[2pt]
\,B(-\ts u)&A(-\ts u)\,
\end{bmatrix}
\end{equation}
with entries from $\Y\ts[[u^{\ts-1}]]$ has the inverse matrix
$$
\begin{bmatrix}
\,\Tt_{11}(u)&\!\!-\,\Tt_{1\ts,\ts-1}(u)\,
\\[2pt]
\,\Tt_{\ts-1,1}(u)&\Tt_{\ts-1,-1}(u)\,
\end{bmatrix}
=
\begin{bmatrix}
\,\At(u)&\!\!-\ts\Bt(u)\,
\\[2pt]
\,\Bt(-\ts u)&\At(-\ts u)\,
\end{bmatrix}
.
$$

Hence the image of $C(u)$ is the Berezinian 
of the matrix with the entries 
from $(\gr\Y)\ts[[u^{\ts-1}]]$ corresponding to the entries of 
\eqref{first}. It is also called the {\it superdeterminant.}

We will show that coefficients of each of the series $C(u)$ and $D(u)$
generate the centre of $\Y\,$. We~will~also~link 
the two series to each other, and to $Z(u)$ at $N=1\,$.
We will use the fact that the comultiplication on $\Y$~maps
\begin{align}
\label{ccdd}
C(u)&\mapsto C(u)\ot C(u)+D(u)\ot D(-\ts u)\,,
\\[4pt]
D(u)&\mapsto C(u)\ot D(u)+D(u)\ot C(-\ts u)\,.
\label{cddc}
\end{align}

Indeed by \eqref{dea},\eqref{deb} and \eqref{deat},\eqref{debt}
the comultiplication on $\Y$~maps $C(u)$ to the product in
$\Y^{\ot\ts2}\ts[[u^{\ts-1}]]$
\begin{gather*}
(\ts A(u)\ot A(u)-B(u)\ot B(-\ts u)\ts)\,\times
\\[2pt]
(\ts\At(-\ts u)\ot\At(-\ts u)+\Bt(u)\ot\Bt(-\ts u)\ts)\ts=
\\[2pt]
(\ts A(u)\,\At(-\ts u)\ts)\ot(\ts A(u)\,\At(-\ts u)\ts)\,+
\\[2pt]
(\ts B(u)\,\Bt(u)\ts)\ot(B(-\ts u)\,\Bt(-\ts u)\ts)\,+
\\[2pt]
(\ts A(u)\,\Bt(u)\ts)\ot(\ts A(u)\,\Bt(-\ts u)\ts)
\\[2pt]
-\,(\ts B(u)\,\At(-\ts u)\ts)\ot(\ts B(-\ts u)\,\At(-\ts u)\ts)\,.
\end{gather*}
The tensor products in the last two displayed lines cancel each other
due to the relation \eqref{baab}, and to the relation
\begin{equation}
\label{abba}
A(u)\,\Bt(-\ts u)+B(-\ts u)\,\At(-\ts u)=0
\end{equation}
obtained by setting $i=1$ and $j=2$ in \eqref{zij} when $N=1\,$.
The sum of the tensor products 
in the middle two of the six lines  
displayed above is the right hand side of~\eqref{ccdd}
by definition. Similarly, the comultiplication 
maps $D(u)$ to 
\begin{gather*}
(\ts A(u)\ot B(u)+B(u)\ot A(-\ts u)\ts)\,\times
\\[2pt]
(\ts\Bt(u)\ot\At(u)+\At(-\ts u)\ot\Bt(u)\ts)\ts=
\\[2pt]
-\,
(\ts A(u)\,\Bt(u)\ts)\ot(\ts B(u)\,\At(u)\ts)\,+
\\[2pt]
(\ts B(u)\,\At(-\ts u)\ts)\ot(\ts A(-\ts u)\,\Bt(u)\ts)\,+
\\[2pt]
(\ts A(u)\,\At(-\ts u)\ts)\ot(\ts B(u)\,\Bt(u)\ts)\,+
\\[2pt]
(\ts B(u)\,\Bt(u)\ts)\ot(\ts A(-\ts u)\,\At(u)\ts)\,.
\end{gather*}
The tensor products in the middle two lines of this display 
cancel each other by the relations
\eqref{baab} and \eqref{abba}.
The sum of the tensor products in the last two lines of this display
is the right hand side of~\eqref{cddc}. So we have \eqref{ccdd} and
\eqref{cddc}. 

Now consider the matrix with entries from $\Y\ts[[u^{\ts-1}]]$
\begin{equation}
\label{cd}
\begin{bmatrix}
\,C(u)&D(u)\,
\\[2pt]
\,D(-\ts u)&C(-\ts u)\,
\end{bmatrix}
\,.
\end{equation}
The two assignments \eqref{ccdd} and \eqref{cddc} imply that
applying the comultiplication on $\Y$ to 
this matrix amounts to multiplying \eqref{cd} by itself
as a matrix, while taking tensor products of entries
instead of usual multiplication. This
means that the matrix \eqref{cd} is {\it comultiplicative\/} for~$\Y\,$. 

Due to \eqref{cudu}, the antiautomorphism \eqref{inverse} of $\Y$~maps
\begin{align*}
C(u)&\mapsto(\ts Z(-\ts u)^{-1}A(-\ts u)\ts)\,\At(u)=Z(u)^{-1}\ts C(-\ts u)\,,
\\[2pt]
D(u)&\mapsto-\,(\ts Z(u)^{-1}\ts B(u)\ts)\,\Bt(u)=-\,Z(u)^{-1}\ts D(u)\,.
\end{align*}
Here we used
d the relation $Z(-\ts u)=Z(u)\,$. 
We also used the description of the square
of the antiautomorphism \eqref{inverse} of $\Y\,$, see the very end
of Section \ref{sec:5}. Hence the antiautomorphism \eqref{inverse} of $\Y$ maps
the matrix \eqref{cd} to
\begin{equation*}
Z(u)^{-1}
\begin{bmatrix}
\,C(-\ts u)&-\ts D(u)\,
\\[2pt]
\,-\ts D(-\ts u)&C(u)\,
\end{bmatrix}
\,.
\end{equation*}

On the other hand, by the axioms of the anipodal map the comultiplicativity
of the matrix \eqref{cd} for $\Y$ 
implies that \eqref{inverse} inverts this matrix.
By equating to the identity matrix
the product of \eqref{cd} with the last displayed matrix 
we obtain the relations $C(u)\,D(u)=D(u)\,C(u)$ and
\begin{equation}
\label{det}
C(u)\,C(-\ts u)-D(u)\,D(-u)=Z(u)\,.
\end{equation}
Thus $Z(u)$ is equal to the determinant of the matrix \eqref{cd}. 
This yields explicit expressions
for the coefficients of the series $Z(u)$ in terms of those of
the series $C(u)$ and $D(u)\,$. 
Pairwise commutativity of all entries of the matrix \eqref{cd}
will follow from centrality of their coefficients in $\Y\,$.

Due to \eqref{abu},\eqref{tau},\eqref{tbu}
the homomorphism 
\eqref{surject} 
maps
\begin{align*}
C(u)&\mapsto
\frac{u-a}u\,
\frac{(u-a)\,u}{u^{\ts2}-a^{\ts2}-a}=
\frac{(u-a)^{\ts2}}{u^{\ts2}-a^{\ts2}-a}
\,\,,
\\[4pt]
D(u)&\mapsto
\frac{\,b\,}u\,
\frac{-\,b\,u}{u^{\ts2}-a^{\ts2}-a}=
\frac{-\,a}{u^{\ts2}-a^{\ts2}-a}
\,\,.
\end{align*}
Hence the matrix \eqref{cd} gets mapped by \eqref{surject} to the matrix 
\begin{equation*}
\frac1{u^{\ts2}-a^{\ts2}-a}\,
\begin{bmatrix}
\,(u-a)^{\ts2}\!\!&\!\!-\,a\,
\\[2pt]
-\,a\!&(u+a)^{\ts2}\,
\end{bmatrix}
\,.
\end{equation*}

According to general conventions of Section \ref{sec:1}
for each $p=1\lc n$ denote $a_{\ts p}=\iota_p(a)$
in the algebra $\Un\ts$. Then $\deg a_{\ts p}=0$ relative to
the $\ZZ_{\ts2}$-grading on $\Un\ts$.
Hence the elements $a_1\lc a_n$ commute with each other.

Consider the homomorphism $\ga_{\ts n}:\Y\to\Un$
defined as in Section \ref{sec:4} but for $N=1\,$.
The arguments above prove that $\ga_{\ts n}$ maps the matrix \eqref{cd} to
the product over $p=1\lc n$ of the matrices
\begin{equation}
\label{ap}
\frac1{u^2-a_p^2-a_p}\,
\begin{bmatrix}
\,(u-a_p)^{\ts2}\!\!&\!\!-\,a_p\,
\\[2pt]
-\,a_p\!&(u+a_p)^{\ts2}\,
\end{bmatrix}
\,.
\end{equation}
The matrices \eqref{ap} commute, 
so the ordering of the factors in the product does not matter.
Moreover the entries of the product of all these $n$ matrices
are rational functions of 
$u$ with values in the 
ring symmetric of polynomials in $a_1\lc a_n$ with complex coefficients.

Note that conjugating each matrix \eqref{ap} by the matrix
$$
\begin{bmatrix}
\,\,0&1\,\,
\\
\,\,1&0\,\,
\end{bmatrix}
$$
amounts to changing the sign of $u$ in it. 
Thus the product of the $n$ matrices \eqref{ap}
can be written as the matrix
$$
\begin{bmatrix}
\,\,\phi_{\ts n}(u)&\,\psi_{\ts n}(u)\,\,
\\[2pt]
\,\,\psi_{\ts n}(-\ts u)&\,\phi_{\ts n}(-\ts u)\,\,
\end{bmatrix}
$$
for certain $\phi_{\ts n}(u)$ and $\psi_{\ts n}(u)\,$. 
Here $\psi_{\ts n}(-\ts u)=\psi_{\ts n}(u)$ 
as all $n$ matrices \eqref{ap} are symmetric and pairwise~commute.
Moreover, it is easy to verify by induction on $n$ that 
\begin{equation*}
\phi_{\ts n}(u)-\phi_{\ts n}(-\ts u)=
4\,u\,\psi_{\ts n}(u)\,.
\end{equation*}

Indeed, for $n=1$ this relation 
is obvious. If $n>1$ and
this relation holds for $n-1$ instead of $n\,$, then we have
\begin{gather*}
(\ts u^2-a_p^2-a_p\ts)\,
(\,\phi_{\ts n}(u)-\phi_{\ts n}(-\ts u)\ts)\,=
\\[2pt]
(u-a_p)^{\ts2}\,\phi_{\ts n-1}(u)-a_p\,\psi_{\ts n}(u)
\\[2pt]
-\,(u+a_p)^{\ts2}\,\phi_{\ts n-1}(-\ts u)+a_p\,\psi_{\ts n}(-\ts u)=
\\[2pt]
(\ts u^2+a_p^2\ts)\,(\,\phi_{\ts n-1}(u)-\phi_{\ts n-1}(-\ts u)\ts)
\\[2pt]
-\,2\,u\,a_p\,(\,\phi_{\ts n-1}(u)+\phi_{\ts n-1}(-\ts u)\ts)=
\\[2pt]
(\ts u+a_p\ts)^{\ts2}\,(\,\phi_{\ts n-1}(u)-\phi_{\ts n-1}(-\ts u)\ts)
\\[2pt]
-\,2\,u\,a_p\,(\,\phi_{\ts n-1}(u)-\phi_{\ts n-1}(-\ts u)\ts)
\\[2pt]
-\,2\,u\,a_p\,(\,\phi_{\ts n-1}(u)+\phi_{\ts n-1}(-\ts u)\ts)=
\\[2pt]
4\,u\,(\ts u+a_p\ts)^{\ts2}\,\psi_{\ts n-1}(u)-4\,u\,a_p\,\phi_{\ts n-1}(u)=
\\[2pt]
4\,u\,(\ts u^2-a_p^2-a_p\ts)\,\psi_{\ts n}(u)\,.
\end{gather*}

The kernels of homomorphisms $\ga_{\ts n}$ 
with $n=1,2,\,\ldots$ have zero intersection in $\Y\,$, see the end of 
Section~\ref{sec:4}. Hence we get the relations $D(-\ts u)=D(u)$ and
\begin{equation}
\label{ccu}
C(u)-C(-\ts u)=4\,u\,D(u)
\end{equation}
in $\Y\ts[[u^{\ts-1}]]\,$. Moreover, because for any $n$ the images
of the coefficients of the series $C(u)$ and $D(u)$ relative
to the homomorphism $\ga_{\ts n}$ belong to the centre of $\Un\,$, 
the coefficients themselves belong
to the centre of $\Y\,$.

Just by the definitions \eqref{cudu} we have the expansions
$$
C(u)=1+C_{\ts1}\ts u^{-1}+C_{\ts2}\ts u^{-2}+\ldots
$$
for certain central elements $C_{\ts1}\,,C_{\ts2}\,,\,\ldots\in\Y$ and 
$$
D(u)=D_{\ts2}\ts u^{-2}+D_{\ts4}\ts u^{-4}+\ldots
$$
for another central elements $D_{\ts2}\,,D_{\ts4}\,,\,\ldots\in\Y\,$. 
Here we also used the relation $D(-\ts u)=D(u)\,$. By \eqref{ccu}~we~get
$$
C_{\ts1}=2\ts D_{\ts2}\,,\ 
C_{\ts3}=2\ts D_{\ts4}\,,\ 
\ldots\,\,.
$$

Now consider the $\ZZ\ts$-graded algebra $\grp\Y$ 
defined as in Section \ref{sec:4}
but for $N=1\,$. Take the twisted current Lie superalgebra \eqref{g} 
with $N=1\,$. For $r\ge1$ consider the element of $\grp\Y$ 
corresponding to $C_{\ts2\ts r-1}\in\Y\,$. 
Via the isomorphism $\operatorname{U}(\ts\g\ts)\to\grp\Y$
defined by \eqref{get}, this element of $\grp\Y$ corresponds to 
\begin{equation}
\label{71}
-\,2\,(\,e_{11}+e_{-1,-1}\,)\ts\,u^{\,2\ts r-2}
=-\,2\,a\,u^{\,2\ts r-2}\in\g\,.
\end{equation}

Due to \cite[Proposition 3.6]{N3}
the latter elements of $\g$ with $r=1,2,\,\ldots$
freely generate the centre of $\operatorname{U}(\ts\g\ts)\,$.
Therefore $C_{\ts1}\,,C_{\ts3}\,,\,\ldots$
freely generate the centre of $\Y\,$.
They get degrees 
$0\,,2\,,\,\ldots$ by the $\ZZ\ts$-filtration
defining $\grp\Y\,$. 

By \cite[Theorem 3.4]{N3}
the coefficients $Z_{\ts2},Z_{\ts4},\ldots$ of 
$Z(u)$ for $N=1$ also freely generate the centre of $\Y\,$.
They have degrees $0\,,2\,,\,\ldots$ by the same $\ZZ\ts$-filtration on $\Y\,$.
The left hand side of 
\eqref{det} involves both
$C_{\ts1}\,,C_{\ts3}\,,\,\ldots$ and
$C_{\ts2}\,,C_{\ts4}\,,\,\ldots\,\,$. To express 
$Z_{\ts2}\,,Z_{\ts4}\,,\,\ldots$ in
$C_{\ts1}\,,C_{\ts3}\,,\,\ldots$ only
we will use the homomorphisms $\ga_{\ts n}:\Y\to\Un\,$.

By our argument using the matrix \eqref{cd},
the image of the series $C(u)$ by $\ga_{\ts n}$ equals $\phi_{\ts n}(u)\,$. 
Consider $\phi_{\ts n}(u)$ as a formal power series in $u^{\ts-1}$
with coefficients being some 
polynomials in $a_1\lc a_n\,$.
By taking only the top degree 
components of these coefficients,
we obtain from $\phi_{\ts n}(u)$ 
\begin{gather*}
\prod_{p}\, 
\frac{(\ts u-a_{\ts p})^{\ts2}\!}
{\!u^{\ts2}-a_{\ts p}^{\ts2}}=\,
\prod_{p}\, 
\frac{u-a_{\ts p}}{u+a_{\ts p}}\,=
\\[0pt]
\notag
\exp\,\biggl(-\,\sum_{r\ge1}\,
\frac{\,2\ts a_1^{\ts2\ts r-1}+\ldots+\ts2\ts a_n^{\ts2\ts r-1}}
{(\ts2r-1)\,u^{\ts2\ts r-1}}
\,\biggr)\,.
\end{gather*}
The latter equality is obtained by taking the logarithm
of the product and then exponentiating.
The coefficients  of the above series 
at $u^{\ts-1},u^{\ts-3}\lc u^{\ts1-2\ts n}$
are algebraically independent. 
It follows that the coefficients of 
$\phi_{\ts n}(u)$ at 
$u^{\ts-1},u^{\ts-3}\lc u^{\ts1-2\ts n}$ 
are also algebraically independent.
This provides another proof of algebraic independence
of the central elements $C_{\ts1}\,,C_{\ts3}\,,\,\ldots$ 
of the Yangian $\Y\,$.

Now denote by $\om_{\ts n}(u)$ be the image of the series $Z(u)$ by
the homomorphism $\ga_{\ts n}\,$. 
Due to \eqref{zz} our $\om_{\ts n}(u)$ equals
\begin{gather*}
\prod_{p}\, 
\frac{u^{\ts2}-a_{\ts p}^{\ts2}+a_{\ts p}}
{u^{\ts2}-a_{\ts p}^{\ts2}-a_{\ts p}}\,=\,
\prod_{p}
\left(1+
\frac{2\ts a_{\ts p}}{u^{\ts2}-a_{\ts p}^{\ts2}-a_{\ts p}}
\right)=
\\[0pt]
\prod_{p}\,
\biggl(1+\,\sum_{r\ge1}\,
\frac{\,2\ts a_{\ts p}\ts(\ts a_{\ts p}^{\ts2}+a_{\ts p})^{\,r-1}}
{u^{\ts2\ts r}}
\,\biggr)
\end{gather*}
where again $p=1\lc n\,$. Also see the end of Section \ref{sec:6}. 
Consider $\om_{\ts n}(u)$ as a formal power series in $u^{\ts-1}$
with the coefficients being 
polynomials in $a_1\lc a_n\,$. For $r\ge1$ the top degree component 
of the coefficient 
at $u^{\ts-2\ts r}$ is
\begin{equation*}
2\ts a_1^{\ts2\ts r-1}+\ldots+2\ts a_n^{\ts2\ts r-1}\,.
\end{equation*}
Therefore the coefficients of $\om_{\ts n}(u)$ 
at $u^{\ts-2},u^{\ts-4}\lc u^{\ts-2\ts n}$ are 
algebraically independent polynomials in $a_1\lc a_n\,$.
Without relying on \cite{N3} the latter fact implies the freeness of 
the generators $Z_{\ts2}\,,Z_{\ts4}\,,\,\ldots$ of the centre of $\Y\,$.

We can uniquely express the coefficients of 
$\om_{\ts n}(u)$ and $\phi_{\ts n}(u)$ at $u^{\ts-2\ts n}$
in the coefficients of the same series $\phi_{\ts n}(u)$ at 
$u^{\ts-1},u^{\ts-3}\lc u^{\ts1-2\ts n}\,$.
Hence we express $Z_{\ts2\ts n}$ and 
$C_{\ts2\ts n}$ in $C_{\ts1}\,,C_{\ts3}\,\lc C_{\ts2\ts n-1}\,$.
We used the fact that $C_{\ts2\ts n}$ is of degree 
$2\ts n-2$ relative to the second $\ZZ\ts$-filtration on $\Y\,$. 

Also we can uniquely express the coefficients of
$\phi_{\ts n}(u)$ at $u^{\ts1-2\ts n}$ and $u^{\ts-2\ts n}$
in the coefficients of the series $\om_{\ts n}(u)$ at
$u^{\ts-2},u^{\ts-4}\lc u^{\ts-2\ts n}\,$. 
Thus we express $C_{\ts2\ts n-1}$ and 
$C_{\ts2\ts n}$ in $Z_{\ts2}\,,Z_{\ts4}\,,\,\ldots,Z_{\ts2\ts n}\,$.


\section*{Appendix}
In this additional section we will introduce one more family 
of generators the centre of $\Y\,$. 
We will use the defining relations of the algebra
$\Y$ without invoking its representation theory.
Consider two elements of the algebra 
$(\End\C)^{\ot\ts2}$
$$
I=E_{\ts11}\ot E_{\,-1,-1}
\ \ \text{and}\ \ 
J=E_{\,-1,-1}\ot E_{\ts11}\,.
$$
Notice that by the definition of the element $K$ we have
\begin{equation}
\label{ijk}
I\ts K=K\ts I=0
\ \ \text{and}\ \ 
J\ts K=K\ts J=0
\,.
\end{equation}

We will also work with elements of the algebra
\begin{equation}
\label{trial}
(\End\C)^{\ot\ts 3}\ot\Y\,[[u^{\ts-1},v^{\ts-1}]]\,.
\end{equation}
By using \eqref{3.3} and \eqref{3.333}
we get an equality in that algebra
\begin{gather*}
(\ts S_{\ts13}\ts(-\ts u\,,-\ts v)\,R_{\ts12}\ts(u\,,\ns v)\ot1\ts)\,\ts 
T_1(u)\,T_2(v)\,\Tp_3(v)=
\\[2pt]
T_2(v)\,\Tp_3(v)\,T_1(u)\,
(\ts S_{\ts13}\ts(-\ts u\,,-\ts v)\,R_{\ts12}\ts(u\,,\ns v)\ot1\ts)\,.
\end{gather*}
Denote the left and right hand sides of this equality by $F$ and $G$ 
respectively. We will use the equalities in 
\eqref{trial}
\begin{align}
\label{ii}
(\ts I_{\ts23}\ot1\ts)\,F\,(\ts I_{\ts23}\ot1\ts)&=
(\ts I_{\ts23}\ot1\ts)\,G\,(\ts I_{\ts23}\ot1\ts)\,,
\\[2pt]
\label{ij}
(\ts I_{\ts23}\ot1\ts)\,F\,(\ts J_{\ts23}\ot1\ts)&=
(\ts I_{\ts23}\ot1\ts)\,G\,(\ts J_{\ts23}\ot1\ts)\,.
\end{align}

One can verify directly that in $(\End\C)^{\ot\ts 3}(u\,,\ns v)$
\begin{gather*}
I_{\ts 23}\,S_{\ts13}\ts(-\ts u\,,-\ts v)\,R_{\ts12}\ts(u\,,\ns v)=
\\[0pt]
\biggl(1-\frac{2\ts v+1}{u^2-v^2}\biggr)\ot I+
\frac1{u^2-v^2}\ot E_{\,1,-1}\ot E_{\,-1,1}\,+
\\[0pt]
\biggl(\,
\frac{u-v-1}{(u-v)^2}\,E_{\,-1,1}-\frac{u+v+1}{(u+v)^2}\,E_{\,1,-1}
\biggr)\,\ot
\\[0pt]
\sum_{j}\,E_{\,1j}\ot E_{\,-1,\ts j}\,(-1)^{\,\bj}\,.
\end{gather*}
Due to \eqref{ijk},
the summand appearing in the last two lines of the above display
does not contribute to the left hand sides of 
the equalities \eqref{ii} and \eqref{ij}. 
Indeed, the element of $(\End\C)^{\ot\ts 2}$
in the last line of that display factorizes as
$
(\ts E_{\,11}\ot E_{\,-1,1}\ts)\,K
$
while by using \eqref{ktt} we get
\begin{gather*}
(\ts K_{\ts23}\ot1\ts)\,
T_1(u)\,T_2(v)\,\Tp_3(v)\,
=
\\[2pt]
T_1(u)\,\Tp_3(v)\,T_2(v)\,
(\ts K_{\ts23}\ot1\ts)\,.
\end{gather*}

One can also verify directly that in $(\End\C)^{\ot\ts 3}(u\,,\ns v)$
\begin{gather*}
S_{\ts13}\ts(-\ts u\,,-\ts v)\,R_{\ts12}\ts(u\,,\ns v)\,I_{\ts 23}=
\\[0pt]
\biggl(1-\frac{2\ts v+1}{u^2-v^2}\biggr)\ot I-
\frac1{u^2-v^2}\ot E_{\,-1,1}\ot E_{\,1,-1}\,+
\\[0pt]
\biggl(\,
\frac{u+v+1}{u^2-v^2}\,E_{\,1,-1}-\frac{u-v-1}{u^2-v^2}\,E_{\,-1,1}
\biggr)\,\ot
\\[0pt]
\sum_{i}\,E_{\,i\ts1}\ot E_{\,i\ts,-1}\,.
\end{gather*}
Again due to \eqref{ijk},
the summand in the last two displayed lines
does not contribute to the right hand side of \eqref{ii}.
Indeed, the element of $(\End\C)^{\ot\ts 2}$
in the last displayed line factorizes as
$
K\ts(\ts E_{\,11}\ot E_{\,1,-1}\ts)
$
while we have
\begin{gather}
\label{again}
T_2(v)\,\Tp_3(v)\,T_1(u)\,(\ts K_{\ts 23}\ot1\ts)\,=
\\[2pt]
\notag
(\ts K_{\ts23}\ot1\ts)\,
\Tp_3(v)\,T_2(v)\,T_1(u)\,.
\end{gather}
Here we used the relation in 
$(\End\C)^{\ot\ts 2}\ot\Y\,[[u^{\ts-1}]]$
$$
T_1(u)\,\Tp_2(u)\,(\ts K\ot1\ts)=
(\ts K\ot1\ts)\,\Tp_2(u)\,T_1(u)
$$
which is obtained from \eqref{3.3} similarly to the relation \eqref{ktt}.

One can also verify directly that in $(\End\C)^{\ot\ts 3}(u\,,\ns v)$
\begin{gather*}
S_{\ts13}\ts(-\ts u\,,-\ts v)\,R_{\ts12}\ts(u\,,\ns v)\,J_{\ts 23}=
\\[0pt]
\biggl(1+\frac{2\ts v-1}{u^2-v^2}\biggr)\ot J+
\frac1{u^2-v^2}\ot E_{\,1,-1}\ot E_{\,-1,1}\,+
\\[0pt]
\biggl(\,
\frac{u-v+1}{u^2-v^2}\,E_{\,1,-1}-\frac{u+v-1}{u^2-v^2}\,E_{\,-1,1}
\biggr)\,\ot
\\[0pt]
\sum_{i}\,E_{\,i\ts,-1}\ot E_{\,i\ts1}\,(-1)^{\,\bi}\,.
\end{gather*}
Again due to \eqref{ijk},
the summand in the last two displayed lines
does not contribute to the right hand side of \eqref{ij}.
Indeed, the element of $(\End\C)^{\ot\ts 2}$
in the last displayed line factorizes as
$
K\ts(\ts E_{\,1,-1}\ot E_{\,11}\ts)
$
while we still have \eqref{again}.

By using \eqref{cudu}
we can now see that the equality \eqref{ii}
of elements of the algebra \eqref{trial} is equivalent to the equality
\begin{gather*}
T(u)\,
\biggl(\!
\biggl(1-\frac{2\ts v+1}{u^2-v^2}\biggr)\ot\ts C(v)
\,-\,\frac{1\ot D(-\ts v)}{u^2-v^2}\,\biggr)
\\[0pt]
=\biggl(\!
\biggl(1-\frac{2\ts v+1}{u^2-v^2}\biggr)\ot\ts C(v)
\,-\,\frac{1\ot D(v)}{u^2-v^2}\,\biggr)\ts\,T(u)
\end{gather*}
of elements the algebra 
\begin{equation}
\label{CY}
(\End\C)\ot\Y\,[[u^{\ts-1},v^{\ts-1}]]\,.
\end{equation}
The equality \eqref{ij} is now equivalent to the equality in~\eqref{CY}
\begin{gather*}
T(u)\,
\biggl(\!
\biggl(1-\frac{2\ts v+1}{u^2-v^2}\biggr)\ot\ts D(v)
\,-\,\frac{1\ot\ts C(-\ts v)}{u^2-v^2}\,\biggr)
\\[0pt]
=\biggl(\!
\biggl(1+\frac{2\ts v-1}{u^2-v^2}\biggr)\ot\ts D(v)
\,-\,\frac{1\ot C(v)}{u^2-v^2}\,\biggr)\ts\,T(u)\,.
\end{gather*}
By changing $v$ to $-\ts v$ in the latter two equalities we get
\begin{gather*}
T(u)\,
\biggl(\!
\biggl(1+\frac{2\ts v-1}{u^2-v^2}\biggr)\ot\ts C(-\ts v)
\,-\,\frac{1\ot D(v)}{u^2-v^2}\,\biggr)
\\[0pt]
=\biggl(\!
\biggl(1+\frac{2\ts v-1}{u^2-v^2}\biggr)\ot\ts C(-\ts v)
\,-\,\frac{1\ot D(-\ts v)}{u^2-v^2}\,\biggr)\ts\,T(u)\,,
\\[0pt]
T(u)\,
\biggl(\!
\biggl(1+\frac{2\ts v-1}{u^2-v^2}\biggr)\ot\ts D(-\ts v)
\,-\,\frac{1\ot\ts C(v)}{u^2-v^2}\,\biggr)
\\[0pt]
=\biggl(\!
\biggl(1-\frac{2\ts v+1}{u^2-v^2}\biggr)\ot\ts D(-\ts v)
\,-\,\frac{1\ot C(-\ts v)}{u^2-v^2}\,\biggr)\ts\,T(u)\,.
\end{gather*}

Note that using the matrix with entries from $\CC\ts(u\,,\ns v)$
$$
O\ts(u\,,\ns v)=
\begin{bmatrix}
\displaystyle\ 1-\frac{2\ts v+1}{u^2-v^2}\ 
&
\displaystyle\ -\,\frac{1}{u^2-v^2}\ 
\\[12pt]
\displaystyle\ -\,\frac{1}{u^2-v^2}\ 
&
\displaystyle\ 1+\frac{2\ts v-1}{u^2-v^2}\ 
\end{bmatrix}
$$
the four equalities obtained above can be combined to
an equality of matrices with coefficients in the algebra~\eqref{CY}
\begin{gather*}
O\ts(u\,,\ns v)\ts\,T(u)\ts
\begin{bmatrix}
\,1\ot C(v)\hspace{9pt}&1\ot D(v)\hspace{7pt}\,
\\[2pt]
\,1\ot D(-\ts v)&1\ot C(-\ts v)\,
\end{bmatrix}
=
\\[2pt]
\begin{bmatrix}
\,1\ot C(v)\hspace{9pt}&1\ot D(v)\hspace{7pt}\,
\\[2pt]
\,1\ot D(-\ts v)&1\ot C(-\ts v)\,
\end{bmatrix}
\ts T(u)\ts\,O\ts(u\,,\ns v)\,.
\end{gather*}

Now write
\vspace{-12pt}
$$
O\ts(u\,,\ns v)=
\begin{bmatrix}
\,\,x&z\,\,
\\
\,\,z&y\,\,
\end{bmatrix}
$$
for short. Then multiply the first of our four equalities~by
$$
\left(\ts y-\frac{z}{4\ts v}\ts\right)
\frac1{x\ts y-z^{\ts2}}\,\,,
$$
both the second and the fourth equalities by
$$
\frac{y}{4\ts v\,(\ts x\ts y-z^{\ts2}\ts)}\,\,,
$$
and the third equality by 
$$
\frac{-\ts z}{4\ts v\,(\ts x\ts y-z^{\ts2}\ts)}\,\,.
$$
By taking the sum of the resulting equalities
and using 
the relation $x-y=4\ts v\ts z\,$, we obtain 
that in the algebra \eqref{CY} the element $T(u)$ commutes with
$$
1\ot C(v)+\frac{1\ot D(v)+1\ot D(-\ts v)}{4\ts v}\,\,.
$$
This implies the centrality in the algebra $\Y$
of all the cofficients of the series 
\begin{equation}
\label{anoser}
C(v)+\frac{D(v)+D(-\ts v)}{4\ts v}\,\,.
\end{equation}

Now take the twisted current Lie superalgebra \eqref{g} with $N=1\,$.
For any $r\ge1$ consider the element of $\grp\Y$
that corresponds to the coefficient at $v^{\,1-2\ts r}$ of 
the series \eqref{anoser}.
Via the isomorphism $\operatorname{U}(\ts\g\ts)\to\grp\Y$
defined by~\eqref{get}, 
this element of $\grp\Y$ corresponds to \eqref{71}.
Hence by \cite[Proposition 3.6]{N3}
the coefficients of the series \eqref{anoser} at
$v^{\ts-1},v^{\ts-3},\ldots$ freely generate the centre of $\Y\,$. 


\section*{Discussion}

The first version of this article was 
used in \cite{CW} to give a Drinfeld presentation 
of the algebra $\YN\,$. That version did not include
our Appendix. More recently in \cite{CH} the 
coefficients of the series $C(u)$ were explicitly related
to the central elements of $\Y$ 
introduced in~\cite{PS3}.

Towards the end of our Introduction we mentioned
the quantum Berezinian for 
the Yangian of $\mathfrak{gl}_{\,1|1}\,$.
This is the specialization
to $M=N=1$ of the quantum Berezinian \cite{N1}
for the Yangian of any general linear Lie superalgebra 
$\mathfrak{gl}_{\ts M|N}\,$.
It would be interesting to extend our definition of 
$C(u)$ to the Yangian $\YN$ with any \text{$N>1\,$.}

\vfill



\end{document}